\documentclass[11pt,reqno]{amsart}
\usepackage{amsmath,amssymb,amsthm}
\usepackage[margin=1.2in]{geometry}
\usepackage{hyperref}
\hypersetup{colorlinks=true,allcolors=blue,breaklinks=true,
 pdfauthor={Sihan Wei},pdftitle={Nuclear dimension and ideals of Cuntz-Pimsner algebras associated with S-gap shifts}}
\makeatletter
\renewcommand{\subsection}{\@startsection{subsection}{2}{\z@}%
  {.7\linespacing\@plus.25\linespacing}{.2\linespacing}%
  {\normalfont\bfseries}}
\makeatother
\newtheorem{thm}{Theorem}[section]
\newtheorem{cor}[thm]{Corollary}
\newtheorem{prop}[thm]{Proposition}
\theoremstyle{remark}
\newtheorem{remark}[thm]{Remark}
\numberwithin{equation}{section}
\newcommand{\Z}{\mathbb Z}
\newcommand{\N}{\mathbb N}
\newcommand{\T}{\mathbb T}
\newcommand{\OO}{\mathcal O}
\newcommand{\nd}{\dim_{\mathrm{nuc}}}
\newcommand{\fd}{\operatorname{fdim}_{\mathrm{nuc}}}
\newcommand{\K}{\mathcal K}
\newcommand{\Lang}{\mathcal L}

\title[Nuclear dimension and ideals of $S$-gap shift algebras]{Nuclear dimension and ideals of Cuntz-Pimsner algebras associated with $S$-gap shifts}
\author{Sihan Wei}
\date{11 December 2026}
\begin{document}
\begin{abstract}
Let $A_S$ be the Carlsen Cuntz--Pimsner algebra of the one-sided
$S$-gap shift, where $\varnothing\ne S\subseteq\N_0$. We prove that
$1\le\nd(A_S)\le2$, with $\nd(A_S)=1$ whenever $S$ is finite or thick.
Here a set is thick if it contains arbitrarily long intervals of
consecutive integers. If $S$ and its complement are both thick, $A_S$
is an essential extension of $C(\T)$ by a stable Kirchberg algebra.
If $S$ is thick and its complement is not, $A_S$ is itself a Kirchberg
algebra.

Suppose $S$ is infinite and not thick. The orbit of the canonical
lift of $0^\infty$ gives an essential ideal $I\cong C(\T)\otimes\K$.
The extension is full, and $A_S/I$ has faithful nuclear dimension one.
For $d\ge2$ the algebras $A_{d\N_0}$ are stably isomorphic to the
even-shift algebra $A_{2\N_0}$. Their unit classes in $K_0$ distinguish
them up to isomorphism.
\end{abstract}
\maketitle

\section{Introduction}\label{sec:main}

Let $\OO_X$ be the Cuntz--Pimsner algebra of a one-sided subshift $X$
over a finite alphabet \cite[Definition~5.1]{Carlsen}. Brix computed
$\nd(\OO_X)=1$ for Sturmian shifts \cite{Brix}. In joint work with Zhuofeng He, the author
obtained the same value for infinite minimal shifts with finitely many
left special elements \cite{HW}. More generally, every surjective
one-sided subshift without periodic points satisfies $\nd(\OO_X)=1$
\cite[Corollary~1.3]{Wei}.

For a fixed alphabet of at least two symbols, the uniform finite bound
of \cite[Theorem~1.1]{Wei} also applies to shifts with periodic points.
When does the nuclear dimension still equal one? A periodic point lifts
to a point with nontrivial isotropy in the groupoid of the canonical
cover \cite[Proposition~2.9]{BC}. We study the ideals and quotients
associated with such orbits for the $S$-gap shifts.

Let $\varnothing\ne S\subseteq\N_0=\{0,1,\ldots\}$. In the one-sided
$S$-gap shift $X_S$, the elements of $S$ are the allowed numbers of
zeros between successive $1$'s \cite{DJ,LM}. Write $A_S=\OO_{X_S}$.
Each $s\in S$ gives a periodic point $(10^s)^\infty$. If $S$ is
infinite, the unbounded gaps also give the fixed point $0^\infty$.
For the even shift ($S=2\N_0$), Brix and Carlsen observed that
$0^\infty$ is a limit point in $X_S$, yet its canonical lift is
isolated \cite[Example~2.2]{BC}. We determine which infinite gap sets
have this property.

Suppose $S$ is infinite and $y\in X_S$ begins with $1$. If $w=u10^j$
is an admissible word of length $\ell$, the gap at the junction gives
\[
 w0^ry\in X_S \quad\Longleftrightarrow\quad r+j\in S
 \qquad(r\ge0).
\]
Let $\Lang_\ell$ be the set of admissible words of length $\ell$, and put
$P_\ell(x)=\{a\in\Lang_\ell:ax\in X_S\}$. Put $S^c=\N_0\setminus S$
and $I=[r,r+\ell-1]_{\Z}$, where $[a,b]_{\Z}=[a,b]\cap\Z$. Since
$j<\ell$ and $0^\ell\in P_\ell(0^ry)$,
\[
 I\subseteq S\ \Longrightarrow\ P_\ell(0^ry)=\Lang_\ell,\qquad
 I\subseteq S^c\ \Longrightarrow\ P_\ell(0^ry)=\{0^\ell\}.
\]
A set containing arbitrarily long integer intervals is called \emph{thick}.

\begin{thm}\label{thm:dimension}
Let $S$ be thick. Then $\nd(A_S)=1$. If $S^c$ is also thick, there is
a unital essential extension
\begin{equation}\label{eq:extension}
 0\longrightarrow J_S\longrightarrow A_S\longrightarrow C(\T)\longrightarrow0
\end{equation}
with $J_S$ a stable UCT Kirchberg algebra. If $S^c$ is not thick,
$A_S$ is a unital UCT Kirchberg algebra.
\end{thm}

The Kirchberg case of Theorem~\ref{thm:dimension} already includes
nonsofic shifts. For example, let
\[
 S_{\rm sq}=\N_0\setminus\{n^2:n\ge0\}
 =\bigsqcup_{n\ge1}[n^2+1,(n+1)^2-1]_{\Z}.
\]
These intervals have lengths $2n$, whereas $S_{\rm sq}^c$ contains no
three consecutive integers. The successive differences in $S_{\rm sq}$
are $1$ within each interval and $2$ between intervals. The unbounded
gaps between successive $2$'s rule out eventual periodicity, so
$X_{S_{\rm sq}}$ is nonsofic \cite[Section~3]{DJ}.

For infinite $S$, the canonical lift of $0^\infty$ is isolated exactly
when $S$ is not thick. In that case its orbit is open, discrete and
countably infinite, with isotropy group $\Z$. The algebra of the
reduction to this orbit is $C(\T)\otimes\K$, where
$\K=\mathcal K(\ell^2(\N))$.

\begin{thm}\label{thm:circle-ideal}
If $S$ is infinite and not thick, there is a unital essential extension
\begin{equation}\label{eq:circle-ideal}
 0\longrightarrow C(\T)\otimes\K\longrightarrow A_S
   \longrightarrow B_S\longrightarrow0
\end{equation}
with $\nd(B_S)=1$. If $S^c$ is thick, $B_S$ is a unital essential
extension of $C(\T)$ by a stable UCT Kirchberg algebra.
If $S^c$ is not thick, $B_S$ is a unital UCT Kirchberg algebra.
\end{thm}

\begin{cor}\label{cor:uniform-bound}
For every nonempty $S\subseteq\N_0$, one has $1\leq\nd(A_S)\leq2$.
If $S$ is infinite and not thick, the extension \eqref{eq:circle-ideal}
is full and $B_S$ has faithful nuclear dimension one.
\end{cor}

For infinite $S$, let $\pi:\widetilde X_S\to X_S$ be the canonical
cover, $\iota$ its canonical section and $G$ the groupoid of the
lifted shift. Put $q=\iota(0^\infty)$ and
\[
 Y=\overline{\{\iota(x):x\in X_S,\ x_n=1\text{ for infinitely many }n\}}.
\]
Let $U_Y$ be the saturation of $\pi^{-1}([1])\cap Y$ in $Y$, where
$[1]=\{x\in X_S:x_0=1\}$. We show that
\[
 \widetilde X_S\setminus Y=
 \begin{cases}
 \varnothing & \text{if }S\text{ is thick},\\
 G\cdot q & \text{otherwise},
 \end{cases}
 \qquad
 Y\setminus U_Y=
 \begin{cases}
 \{p\} & \text{if }S^c\text{ is thick},\\
 \varnothing & \text{otherwise}.
 \end{cases}
\]
The reduction to $U_Y$ gives a Kirchberg algebra. When $S^c$ is thick,
the singleton $\{p\}$ is an orbit over $0^\infty$ with isotropy $\Z$.
Its groupoid algebra is the quotient $C(\T)$ of $C_r^*(G|_Y)$.
For \eqref{eq:extension}, \cite[Theorem~B]{ENSW} gives $\nd(A_S)=1$.
In \eqref{eq:circle-ideal} we show that the extension is full and that
its quotient $B_S=C_r^*(G|_Y)$ has faithful nuclear dimension one.
The estimate $\nd(A_S)\le2$ then follows from
\cite[Theorems~4.7 and~6.4(ii)]{EFS}.

\smallskip
\noindent\emph{Outline of the paper.}
Section~\ref{sec:cover} recalls the finite predecessor sets defining the
cover and the dimension estimates for extensions. In Section~\ref{sec:proofs}
we identify the orbits above $0^\infty$ that give the extensions and
prove the dimension bounds for infinite $S$. Section~\ref{sec:examples}
computes a common full corner and the unit classes for $A_{d\N_0}$,
$d\ge2$ (Corollary~\ref{cor:multiples}), and gives a finite graph
presentation for finite $S$ (Proposition~\ref{prop:finite}).

\section{Preliminaries}\label{sec:cover}

We describe the inverse branches on the canonical cover of $X_S$ and
recall the two extension theorems used in Section~\ref{sec:proofs}.

\subsection{Finite pasts and the canonical cover}\label{subsec:cover}

Fix $\varnothing\ne S\subseteq\N_0$. The one-sided $S$-gap shift
$X=X_S\subseteq\{0,1\}^{\N_0}$, with $(\sigma x)_i=x_{i+1}$, is
defined by the forbidden set \cite[(3.1)--(3.2)]{DJ}
\[
 \begin{cases}
 \{10^n1:0\le n\le M,\ n\notin S\}\cup\{0^{M+1}\},
         & S\text{ finite},\quad M=\max S,\\
 \{10^n1:n\in\N_0\setminus S\},& S\text{ infinite}.
 \end{cases}
\]
A one-sided shift is sofic if its points are the label sequences of
infinite paths in a finite labelled graph \cite[Chapter~3]{LM}.
For $E\subseteq\N_0$, write $E^c=\N_0\setminus E$. Then
\begin{equation}\label{eq:thick}
 E\text{ is not thick}\iff (\exists L\ge1)(\forall r\ge0)\quad
 [r,r+L-1]_{\Z}\cap E^c\ne\varnothing .
\end{equation}
Write $x_{[i,j)}=x_i\cdots x_{j-1}$, with $x_{[i,i)}=\varepsilon=0^0$,
and let $\Lang_\ell$ be the set of admissible words of length $\ell$.
For $w\in\Lang_\ell$ and $x\in X$, put
\[
 [w]=\{y\in X:y_{[0,\ell)}=w\},\qquad
 P_\ell(x)=\{a\in\Lang_\ell:ax\in X\}.
\]

For $0\le k\le\ell$, the $(k,\ell)$-coordinate of $\iota(x)$ consists of
the prefix $x_{[0,k)}$ and the tuple $(P_j(\sigma^k x))_{0\le j\le\ell}$.
Taking the closure in the product of these finite discrete spaces
gives the canonical cover $\widetilde X=\overline{\iota(X)}$
\cite[Chapter~2]{CarlsenThesis}, \cite[Section~2.1, Lemma~2.3]{BC}.
Its factor map $\pi:\widetilde X\to X$ and local homeomorphism
$T:\widetilde X\to\widetilde X$ satisfy
$\pi\iota=\mathrm{id}_X$, $\pi T=\sigma\pi$ and $T\iota=\iota\sigma$.

Assume for the rest of this subsection that $S$ is infinite. Prefixing
zeros creates no new gap, so $0^jX\subseteq X$ for all $j\ge0$. For
$w\in\Lang_\ell\setminus\{0^\ell\}$, let $\tau(w)$ count the zeros
after its last $1$. If $y\in[1]$, the only new gap in $w0^ry$ has length
$r+\tau(w)$, and $w0^\infty$ creates no new gap. Thus
\begin{equation}\label{eq:past}
 \begin{aligned}
 P_\ell(0^ry)&=\{0^\ell\}\cup
       \{w\in\Lang_\ell\setminus\{0^\ell\}:r+\tau(w)\in S\},\qquad r\ge0,\\
 P_\ell(0^\infty)&=\Lang_\ell .
 \end{aligned}
\end{equation}

Let $\widetilde P_j$ be the length-$j$ predecessor set in the
$(0,j)$-coordinate of $\widetilde X$. For $t\in X$ and $|a|=j\le\ell$,
prefixing zeros and then applying the shift gives
$at\in X\iff 0^{\ell-j}at\in X$. Since
$\widetilde P_j(\iota(t))=P_j(t)$ and membership in each predecessor
set is a clopen condition, density of $\iota(X)$ gives
\[
 a\in\widetilde P_j(z)\iff 0^{\ell-j}a\in\widetilde P_\ell(z)
 \qquad(z\in\widetilde X).
\]
The length-$\ell$ past at $(k,\ell)$ agrees with
$\widetilde P_\ell\circ T^k$ on $\iota(X)$ by $T^k\iota=\iota\sigma^k$,
hence everywhere by continuity. The full coordinate is therefore
determined by
\[
 c_{k,\ell}(z)=\bigl(\pi(z)_{[0,k)},\widetilde P_\ell(T^kz)\bigr),
 \qquad c^X_{k,\ell}(x)=c_{k,\ell}(\iota(x)).
\]
These maps separate points, and their fibres
$V(k,\ell;x)=\{z:c_{k,\ell}(z)=c^X_{k,\ell}(x)\}$ form a clopen
basis \cite[Section~2.1]{BC}.

Let $x=ut\in X$ with $|u|=k\le\ell$, and take $t'\in X$ with
$P_\ell(t')=P_\ell(t)$. Since $0^{\ell-k}ut\in X$,
\[
 0^{\ell-k}u\in P_\ell(t)=P_\ell(t')
 \ \Longrightarrow\ 0^{\ell-k}ut'\in X
 \ \Longrightarrow\ ut'\in X .
\]
Now $c^X_{k,\ell}(ut')=(u,P_\ell(t'))=(u,P_\ell(t))=c^X_{k,\ell}(x)$.
Thus
\begin{equation}\label{eq:replace-tail}
 P_\ell(t')=P_\ell(t)\quad\Longrightarrow\quad
 ut'\in X,\qquad \iota(ut')\in V(k,\ell;x).
\end{equation}

For $w\in\Lang_m$, put $C_w=\pi^{-1}([w])$ and $F_w=T^m(C_w)$.
If $z,z'\in C_w$ satisfy $T^mz=T^mz'$, then
$\pi(z)=w\pi(T^mz)=w\pi(T^mz')=\pi(z')$. Hence $z=z'$ by
\cite[Lemma~2.8(i)]{BC}. Since $C_w$ is compact open and $T^m$ is a
local homeomorphism, $F_w$ is clopen and $T^m|_{C_w}:C_w\to F_w$ is a
homeomorphism. Write $b_w$ for its inverse.

The set $H_w=\{z:w\in\widetilde P_m(z)\}$ is clopen. For $y\in X$, any preimage of
$\iota(y)$ in $C_w$ projects to $wy$. Conversely, when $wy\in X$, the
point $\iota(wy)\in C_w$ satisfies $T^m\iota(wy)=\iota(y)$. Thus
\[
 F_w\cap\iota(X)=\{\iota(y):wy\in X\}=H_w\cap\iota(X).
\]
By density of $\iota(X)$, the clopen sets $F_w$ and $H_w$ coincide.
Uniqueness of the preimage and
$0^mX\subseteq X$ give
\begin{equation}\label{eq:branch}
 F_w=\{z:w\in\widetilde P_m(z)\},\qquad
 b_w(\iota(y))=\iota(wy)\ (wy\in X),\qquad F_{0^m}=\widetilde X .
\end{equation}
For $w=\varepsilon$, $F_\varepsilon=C_\varepsilon=\widetilde X$ and
$b_\varepsilon=\mathrm{id}_{\widetilde X}$.

\subsection{Groupoids and graph algebras}\label{subsec:groupoid}
The ideals we consider come from invariant subsets of the canonical
cover. The Deaconu--Renault groupoid of $T$ \cite{Deaconu} is
\[
 G=\{(z,k-m,d):k,m\in\N_0,\ T^kz=T^md,\ z,d\in\widetilde X\},
 \qquad r(z,n,d)=z,\quad s(z,n,d)=d .
\]
We identify $z$ with $(z,0,z)$. Multiplication and inversion are given
by $(z,n,d)(d,j,y)=(z,n+j,y)$ and $(z,n,d)^{-1}=(d,-n,z)$.
Let $V,W$ be open sets such that $T^k|_V$ and $T^m|_W$ are
homeomorphisms onto the same compact open set. The bisections
\[
 B=\{(z,k-m,d):z\in V,\ d\in W,\ T^kz=T^md\}
\]
form a compact open basis, with $1_B^*1_B=1_{s(B)}$ and
$1_B1_B^*=1_{r(B)}$.

By \cite[Sections~2.2--2.3]{BC}, $A_S\cong C_r^*(G)$, with canonical
diagonal $C(\widetilde X)$ and gauge action
\begin{equation}\label{eq:rotation-action}
 (\gamma_\zeta f)(z,n,d)=\zeta^n f(z,n,d)
 \qquad (f\in C_c(G),\ \zeta\in\T).
\end{equation}
Here $\|f\|_r=\sup_z\|\lambda_z(f)\|$, where $\lambda_z$ acts by left
convolution on $\ell^2(s^{-1}(z))$.

For $F\subseteq\widetilde X$, put $G\cdot F=r(s^{-1}(F))$,
$G|_F=r^{-1}(F)\cap s^{-1}(F)$ and $G\cdot z=G\cdot\{z\}$.
Suppose $F$ is locally closed and invariant, so $G\cdot F=F$.
Since $(z,1,Tz)\in G$, we have $z\in F\iff Tz\in F$. Thus the local
inverse branches restrict to $F$, and $H=G|_F$ is the second countable
Hausdorff ample groupoid of $T|_F$.
Directedness of the $\N_0$-action and amenability of $\Z$ give
amenability of $H$ \cite[Theorem~5.13]{RW}. In particular, $C^*(H)=C_r^*(H)$ is
nuclear \cite[Theorems~4.1.4 and~4.1.5]{Sims}. Restriction to the
unit space extends to a faithful conditional expectation
$E_H:C_r^*(H)\to C_0(F)$ \cite[Proposition~4.2.6]{Sims}.

Write $H_z^z=\{g\in H:r(g)=s(g)=z\}$. The groupoid $H$ is minimal if
every orbit is dense in $F$, and topologically principal if units with
trivial isotropy are dense in $F$.

Let $Z\subseteq\widetilde X$ be closed invariant and $W\subseteq Z$
relatively open invariant. Extension by zero and restriction give
the exact sequence for full groupoid algebras
\cite[Proposition~4.3.2]{Sims}. All three reductions are amenable,
and the degree cocycle restricts to each. Hence
\begin{equation}\label{eq:restriction}
 0\longrightarrow C_r^*(G|_W)\longrightarrow C_r^*(G|_Z)
   \longrightarrow C_r^*(G|_{Z\setminus W})\longrightarrow0
\end{equation}
is exact and gauge-equivariant.
If $W$ is dense in $Z$, then $I=C_r^*(G|_W)$ is essential in $C_r^*(G|_Z)$,
that is, $I^\perp=\{a:aI=Ia=0\}=0$, or equivalently $I$ meets each nonzero
ideal nontrivially. Indeed, take $a\in I^\perp$ and set $E=E_{G|_Z}$.
For each compact open $D\subseteq W$, we have $1_D\in I$ and
\[
 1_D E(a^*a)1_D=E((a1_D)^*(a1_D))=0 .
\]
Thus $E(a^*a)$ vanishes on $W$, hence on $Z$. Faithfulness gives $a=0$.

For a sofic shift $X$, the canonical cover is the edge shift of its
left Krieger cover \cite[Remark~2.4]{BC}. The past equivalence relation and the labelled edges are given by
\cite{Krieger,CarlsenSofic}
\[
 x\sim_{\rm past} y\iff P_\ell(x)=P_\ell(y)\ (\ell\ge0),\qquad
 [ax]_{\rm past}\xrightarrow{\ a\ }[x]_{\rm past}\quad(ax\in X).
\]
For a finite graph $E$ without sinks, the groupoid algebra of its edge
shift is $C^*(E)$ \cite[Proposition~4.1 and Theorem~4.2]{KPRR}.
Write $s(a)$ for the initial vertex of an edge $a$ and $r(a)$ for its
terminal vertex. The Cuntz--Krieger relations for the vertex projections $p_v$ and
edge partial isometries $s_a$ are
\begin{equation}\label{eq:graph-relations}
 s_a^*s_a=p_{r(a)},\qquad
 p_v=\sum_{s(a)=v}s_as_a^*,\qquad 1=\sum_{v\in E^0}p_v .
\end{equation}
The vertex projections are mutually orthogonal, as are the range
projections $s_as_a^*$. In the graph groupoid, $p_v=1_{[v]}$ for the cylinder of paths
starting at $v$, and $\gamma_z(s_a)=zs_a$. For a path $\mu=a_1\cdots a_n$
put $s_\mu=s_{a_1}\cdots s_{a_n}$, with $s_v=p_v$ for a path of
length zero. With our convention for source and range,
\cite[Chapter~1]{Raeburn} gives
\[
 C^*(E)=\overline{\operatorname{span}}\{s_\mu s_\nu^*:r(\mu)=r(\nu)\}.
\]
We write $\OO_2$ and $\OO_\infty$ for the Cuntz algebras \cite{Cuntz}.

\subsection{Nuclear dimension of extensions}\label{subsec:dimension}
Write $\nd$ for nuclear dimension \cite[Definition~2.1]{WZ} and $\fd$
for faithful nuclear dimension \cite[Definition~2.13]{EFS}.
For an ideal $I\triangleleft A$ and a compact metrizable space $K$,
\cite[Proposition~2.4, Corollary~2.8 and Proposition~2.9]{WZ} give
\[
 \nd(A/I)\le\nd(A)=\nd(A\otimes\K),\qquad \nd(C(K))=\dim K .
\]

Fix a free ultrafilter $\omega$ on $\N$. For a separable $C^*$-algebra
$B$, let $\iota_\omega:B\to B_\omega$ be the diagonal embedding in the
norm ultrapower. For $L\triangleleft B$, denote the image of
$\ell^\infty(L)$ in $B_\omega$ by $L_\omega$.
By \cite[Definitions~2.3, 2.6 and~2.13]{EFS}, $\fd(B)\le1$ precisely
when there are completely positive contractive order zero maps
$\phi^0,\phi^1:B\to B_\omega$ satisfying
\begin{equation}\label{eq:faithful-dim}
 \phi^0+\phi^1=\iota_\omega,\qquad
 \dim_{\mathrm{nuc}}^\omega(\phi^0)=0,\quad
 \dim_{\mathrm{nuc}}^\omega(\phi^1)\le0,
 \qquad \phi^0\ \text{totally faithful}.
\end{equation}
Here $\dim_{\mathrm{nuc}}^\omega(\phi)\le d$ means that $\phi$ lifts to
a bounded sequence of completely positive maps $\theta_j:B\to B$ with
$\nd(\theta_j)\le d$
\cite[Definition~2.4]{EFS}. By the order zero correspondence
\cite[Corollary~4.1]{WZorder}, $\phi$ induces a homomorphism
\[
 C_0((0,1])\otimes B\longrightarrow B_\omega,\qquad
 t\otimes b\longmapsto\phi(b),\qquad t(s)=s .
\]
The map $\phi$ is totally faithful if this homomorphism is injective.

For a circle action $\gamma$ on $B$, $(B,\gamma)\in\mathcal C_\T(1)$ if and only if
\eqref{eq:faithful-dim} holds with $\phi^0(L)\subseteq L_\omega$ and
$\bar\phi^0:B/L\to B_\omega/L_\omega$ totally faithful for every
$\gamma$-invariant ideal $L$ \cite[Definition~6.1]{EFS}. For every separable $B$,
$\nd(B)\le\fd(B)$ \cite[Proposition~2.14]{EFS}.

Consider an extension $0\to I\to A\xrightarrow{\rho}B\to0$. Let
$\lambda:A\to M(I)$ be multiplication on $I$ and
$\kappa_I:M(I)\to Q(I)=M(I)/I$ the quotient map.
The Busby homomorphism $\beta:B\to Q(I)$ satisfies
$\beta\rho=\kappa_I\lambda$. Write $\langle D\rangle_C$ for the closed
ideal generated by $D$ in $C$, omitting $C$ when it is understood. A
projection $P\in C$ is full if $\langle P\rangle_C=C$.

The extension is full if $\langle\beta(b)\rangle_{Q(I)}=Q(I)$ for
every $0\ne b\in B_+$. It is purely large if each $\overline{aIa^*}$,
$a\in A\setminus I$, contains a stable $C^*$-subalgebra generating $I$
as an ideal \cite[p.~385]{EK}.

A Kirchberg algebra is a separable, simple, nuclear, purely infinite
$C^*$-algebra. The UCT is the universal coefficient theorem of \cite{RS}.
If $I$ is a stable Kirchberg algebra, $B=C(K)$ for a nonempty compact
metrizable $K$, and the extension is essential, then
$\nd(A)=\max\{1,\dim K\}$ by \cite[Theorem~B]{ENSW}.
For a full extension of separable algebras with $I\cong I\otimes\K$,
\cite[Theorem~4.7]{EFS} gives
\begin{equation}\label{eq:efs-bound}
 \nd(A)\le\max\{\nd(I)+1,\fd(B)\}.
\end{equation}

\section{Ideals and nuclear dimension}\label{sec:proofs}

Assume $S$ is infinite and write $X=X_S$. We study the reduction to
the closed invariant set $Y$ in \eqref{eq:Y} and the orbit of
$\iota(0^\infty)$.

\subsection{The Kirchberg ideal}\label{subsec:saturation}
The ideal comes from the saturation of the lifted cylinder $[1]$ in $Y$.
Two distinct gaps in $S$ give disjoint return paths to this cylinder.

Fix $s_0\in S$ and put $y_*=(10^{s_0})^\infty$, $D=\pi^{-1}([1])$.
The saturation $U=G\cdot D$ is open since $r$ is open. Set
\begin{equation}\label{eq:Y}
 \begin{aligned}
 X_\infty&=\{x\in X:x_n=1\text{ for infinitely many }n\},&
 Y&=\overline{\iota(X_\infty)},\\
 D_Y&=D\cap Y,& U_Y&=U\cap Y .
 \end{aligned}
\end{equation}
Let $x\in X_\infty$ and suppose $T^kz=T^m\iota(x)$. With
$w=\pi(z)_{[0,k)}$, \eqref{eq:branch} gives
\[
 z=b_w(T^kz)=\iota(w\sigma^mx)\in\iota(X_\infty).
\]
Thus $\iota(X_\infty)$ is invariant. For each open bisection $B$,
the homeomorphism $r\circ(s|_B)^{-1}$ takes $s(B)\cap\iota(X_\infty)$
onto $r(B)\cap\iota(X_\infty)$. Taking relative closures shows that
$Y$ is invariant. In particular, $U_Y=(G|_Y)\cdot D_Y$.

\begin{prop}\label{prop:core}
Let $B(Y)=C_r^*(G|_Y)$ and $J=C_r^*(G|_{U_Y})$. Then $J$ is a UCT
Kirchberg algebra and an essential ideal of $B(Y)$, and $\nd(B(Y))=1$.
If $S^c$ is not thick, then $U_Y=Y$. If $S^c$ is thick, then
$Y\setminus U_Y=\{p\}$ for a point $p$ satisfying $Tp=p$.
In this case $J$ is stable and $B(Y)/J\cong C(\T)$.
\end{prop}

\begin{proof}
We claim that for $z\in\widetilde X$,
\begin{equation}\label{eq:outside}
 z\notin U\quad\Longleftrightarrow\quad
 c_{k,\ell}(z)=(0^k,\{0^\ell\})
 \quad\text{for every }0\le k\le\ell .
\end{equation}
Suppose $z\notin U$. Then $T^iz\notin D$ for all $i\ge0$, so
$\pi(z)=0^\infty$. For $w\in\widetilde P_\ell(T^kz)$, \eqref{eq:branch}
gives $d=b_w(T^kz)\in G\cdot z$. A $1$ at position $i$ in $w$ would give $T^id\in D$, so $w=0^\ell$.
The word $0^\ell$ belongs to $\widetilde P_\ell(T^kz)$ because
$F_{0^\ell}=\widetilde X$.

Conversely, suppose $T^kz=T^md$ for some $d\in D$ and $k,m\ge0$.
If $m=0$, then $\pi(z)_k=1$, so the length-$(k+1)$ prefix is not
$0^{k+1}$. If $m>0$, let $a=\pi(d)_{[0,m)}$,
$L=\max\{k,m\}$ and $d'=b_{0^{L-m}}(d)$. By \eqref{eq:branch},
\[
 T^Ld'=T^kz,\qquad
 0^{L-m}a=\pi(d')_{[0,L)}\in\widetilde P_L(T^kz).
\]
Here $a$ begins with $1$, so the $(k,L)$-coordinate violates the
condition in \eqref{eq:outside}.

If $S^c$ is not thick, \eqref{eq:thick} gives $L\ge1$ with
$[r,r+L-1]_{\Z}\cap S\ne\varnothing$ for all $r$. For $x=0^ry$, $y\in[1]$, choose
$0\le j<L$ with $r+j\in S$. The admissible word $0^{L-1-j}10^j$
belongs to $P_L(x)$ by \eqref{eq:past}, and $10^{L-1}\in P_L(0^\infty)$.
The clopen set $\{z:\widetilde P_L(z)\ne\{0^L\}\}$ therefore contains
$\iota(X)$ and hence all of $\widetilde X$. By \eqref{eq:outside},
$U=\widetilde X$.

If $S^c$ is thick, for each $j\ge1$ choose $r_j\ge j$ with
$[r_j-j,r_j+j]_{\Z}\subseteq S^c$. Put $x_j=0^{r_j}y_*\in X_\infty$.
Fix $0\le k\le\ell$. For $j>k+\ell$ and $w\in\Lang_\ell\setminus\{0^\ell\}$,
\[
 r_j-k+\tau(w)\in[r_j-j,r_j+j]_{\Z}\subseteq S^c .
\]
By \eqref{eq:past}, $c_{k,\ell}(\iota(x_j))=(0^k,\{0^\ell\})$ eventually.
Compactness and separation by the coordinates yield a unique limit
$p\in Y$, and \eqref{eq:outside} gives $\widetilde X\setminus U=\{p\}$. Since this singleton is invariant, $Tp=p$. Since $T^{r_j}\iota(x_j)=\iota(y_*)\in D_Y$,
each $\iota(x_j)$ lies in $U_Y$, so $p\in\overline{U_Y}$. Thus
\begin{equation}\label{eq:saturation}
 U_Y=
 \begin{cases}
 Y, & S^c\text{ is not thick},\\
 Y\setminus\{p\}, & S^c\text{ is thick}.
 \end{cases}
\end{equation}

Put $H=G|_{U_Y}$. To prove minimality, fix a nonempty relatively open
$N\subseteq Y$. By \eqref{eq:Y} and the clopen basis there are
$x\in X_\infty$ and $0\le k\le\ell$ such that
$\iota(x)\in V(k,\ell;x)\cap Y\subseteq N$. Write
$u=x_{[0,k)}$, $\sigma^kx=0^ry'$ with $y'\in[1]$, and $v=u0^r$.
For every $y\in[1]$, \eqref{eq:past} gives $P_\ell(0^ry)=P_\ell(0^ry')$.
Equations \eqref{eq:replace-tail} and \eqref{eq:branch} then give
\[
 vy\in X,\qquad b_v(\iota(y))=\iota(vy)\in V(k,\ell;x).
\]
The clopen set $b_v^{-1}(V(k,\ell;x)\cap C_v)$ thus contains
$D=\overline{\iota([1])}$. Invariance of $Y$ and $U_Y$ gives the compact
open bisection of $H$
\begin{equation}\label{eq:bisection}
 B_v=\{(b_v(d),|v|,d):d\in D_Y\},\qquad
 s(B_v)=D_Y,\quad r(B_v)\subseteq N\cap U_Y .
\end{equation}
Every $H$-orbit meets $D_Y$ and hence every nonempty open subset of
$U_Y$, by \eqref{eq:bisection}. Thus $H$ is minimal.

Choose $s_1<s_2<\cdots$ in $S$ and put $y=10^{s_1}10^{s_2}1\cdots$.
Every tail of $y$ has infinitely many $1$'s and unbounded gaps, so
$y$ is not eventually periodic. In particular,
\[
 T^m\iota(y)=T^n\iota(y)\ \Longrightarrow\
 \sigma^my=\sigma^ny\ \Longrightarrow\ m=n .
\]
Isotropy is conjugate along the dense orbit of $\iota(y)\in D_Y$,
so $H$ is topologically principal.

Take distinct $s,t\in S$. For $a\in\{s,t\}$, prefixing $y\in[1]$
by $10^a$ introduces just the gap $a$. Hence $\iota([1])\subseteq
F_{10^a}$ by \eqref{eq:branch}, and $D\subseteq F_{10^a}$ by closure.
Let $L_a$ be the bisection of $b_{10^a}|_{D_Y}$. With $h_a=1_{L_a}$
and $e=1_{D_Y}\ne0$ (since $\iota(y_*)\in D_Y$), we have
\[
 h_a^*h_a=e,\qquad h_ah_a^*=1_{b_{10^a}(D_Y)}
 \le 1_{C_{10^a1}\cap Y}\le e.
\]
Since $[10^s1]\cap[10^t1]=\varnothing$, $e$ contains two orthogonal
subprojections equivalent to $e$ and is properly infinite.
In particular, $b_{10^s}(D_Y)\subsetneq D_Y$.

Let $K\subseteq U_Y$ be nonempty and compact open. Take $B_v$ from
\eqref{eq:bisection} with $N=K$ and set $V=b_v(D_Y)$,
$C=B_vL_sB_v^{-1}$. Since $b_v$ is injective,
\[
 s(C)=V\subseteq K,\qquad r(C)=b_v(b_{10^s}(D_Y))\subsetneq V .
\]
Thus $C$ contracts $V$ inside $K$ \cite[Definition~2.1]{AD}.
The compact open bisection $C'=C\sqcup(K\setminus V)$ satisfies
\[
 1_{C'}^*1_{C'}=1_K,\qquad 1_K-1_{C'}1_{C'}^*=1_{V\setminus r(C)}\ne0 .
\]
Hence $1_K$ is infinite in $J$.

By Subsection~\ref{subsec:groupoid}, $H$ is second countable, Hausdorff,
ample and amenable. Thus $J=C_r^*(H)=C^*(H)$ is separable and nuclear.
Minimality and topological principality give simplicity
\cite[Theorem~5.1]{BCFS}. Since $1_K$ is infinite for each nonempty
compact open $K\subseteq U_Y$, \cite[Theorem~4.1]{BCS} gives pure
infiniteness. Amenability gives the UCT
\cite[Lemma~3.5 and Proposition~10.7]{Tu}.

By \eqref{eq:saturation}, $U_Y$ is dense in $Y$, so $J$ is essential
in $B(Y)$ by the criterion following \eqref{eq:restriction}. If
$U_Y=Y$, then $B(Y)=J$ is a unital UCT Kirchberg algebra and has
nuclear dimension one \cite[Theorem~6.7]{RSS}, \cite[Theorem~G]{BBSTWW}.

Otherwise $p\in\overline{U_Y}\setminus U_Y$, so $U_Y$ is noncompact.
If $J$ had a unit, the expectation $E_H:J\to C_0(U_Y)$ would satisfy
\[
 E_H(1_J)1_K=E_H(1_J1_K)=1_K
 \qquad(K\subseteq U_Y\text{ compact open}).
\]
As the $K$ cover $U_Y$, this gives $E_H(1_J)=1\notin C_0(U_Y)$.
Thus $J$ is a nonunital, $\sigma$-unital Kirchberg algebra and is
stable by \cite[Theorem~1.2(i)]{Zhang}.
Since $Tp=p$, the \'{e}tale groupoid $G|_{\{p\}}=\{(p,n,p):n\in\Z\}$
is isomorphic to the discrete group $\Z$. By \eqref{eq:restriction}
and Fourier transform, we obtain the essential extension
\begin{equation}\label{eq:inner}
 0\longrightarrow J\longrightarrow B(Y)\longrightarrow C(\T)
 \longrightarrow0 .
\end{equation}
Since $J$ is a stable Kirchberg algebra, Subsection~\ref{subsec:dimension}
gives
\[
 \nd(B(Y))=\max\{1,\dim\T\}=1 .\qedhere
\]
\end{proof}

\subsection{The orbit of \texorpdfstring{$\iota(0^\infty)$}{the canonical lift of the zero sequence}}\label{subsec:orbit}
In the even shift the canonical lift $q=\iota(0^\infty)$ is isolated
\cite[Example~2.2]{BC}. For infinite $S$ this happens precisely when
$S$ is not thick.

\begin{proof}[Proof of Theorem~\ref{thm:dimension}]
Suppose $S$ is thick. Fix a basic set $V=V(k,\ell;x)$ and write
$x=ut$, with $|u|=k$. If $t=0^ry$, $y\in[1]$, then
$P_\ell(t)=P_\ell(0^ry_*)$ by \eqref{eq:past}.
If $t=0^\infty$, choose $r$ with $[r,r+\ell]_{\Z}\subseteq S$.
Since $0\le\tau(w)<\ell$ for $w\in\Lang_\ell\setminus\{0^\ell\}$,
\eqref{eq:past} gives $P_\ell(0^ry_*)=\Lang_\ell=P_\ell(t)$.
In either case \eqref{eq:replace-tail} gives
$\iota(u0^ry_*)\in V\cap\iota(X_\infty)$.

It follows that $Y=\widetilde X$ and $q\in\overline{\iota(X_\infty)}
\setminus\iota(X_\infty)$ is not isolated. By Proposition~\ref{prop:core},
$\nd(A_S)=\nd(B(Y))=1$. If $S^c$ is thick, \eqref{eq:inner} gives
\eqref{eq:extension} with $J_S=J$. The quotient map is unital since
it takes $1_Y$ to $1_{\{p\}}$. Otherwise $A_S=J$ is a unital UCT
Kirchberg algebra.
\end{proof}

\begin{proof}[Proof of Theorem~\ref{thm:circle-ideal}]
Let $S$ be infinite and not thick. By \eqref{eq:thick}, take $L\ge1$
such that each $[r,r+L-1]_{\Z}$ meets $S^c$. Given $x=0^ry$,
$y\in[1]$, choose $0\le j<L$ with $r+j\notin S$.
The word $w=0^{L-1-j}10^j$ is admissible since it contains only one
$1$, and \eqref{eq:past} gives
\[
 w\notin P_L(x),\qquad P_L(0^\infty)=\Lang_L .
\]
The clopen set $\{z:\widetilde P_L(z)=\Lang_L\}$ meets the dense
set $\iota(X)$ only at $q$, and therefore equals $\{q\}$.

Put $O=G\cdot q$. Since $Tq=q$, every $z\in O$ satisfies $T^mz=q$
for some $m\ge0$. Taking $w=\pi(z)_{[0,m)}$ in \eqref{eq:branch}
gives $z=b_w(q)=\iota(w0^\infty)$. Conversely
$T^m\iota(x)=\iota(\sigma^mx)$, so
\begin{equation}\label{eq:isolated-orbit}
 O=\bigcup_{m\ge0}T^{-m}(\{q\})
  =\{\iota(x):x\in X,\ \sigma^mx=0^\infty\text{ for some }m\ge0\}.
\end{equation}
Each $b_w(q)$ is isolated since $b_w$ is an open embedding. There are
countably many finite words, and $\iota(0^j10^\infty)$, $j\ge0$, are
distinct points of $O$. Thus $O$ is open, discrete and countably infinite.
Being open and disjoint from $\iota(X_\infty)$, it misses $Y$.

Fix a basic set $V=V(k,\ell;x)$ and put $u=x_{[0,k)}$.
If $\iota(u0^ry)\in V$ for some $r\ge0$ and $y\in[1]$, then
$V=V(k,\ell;u0^ry)$. By \eqref{eq:past} and \eqref{eq:replace-tail},
\[
 \iota(u0^r10^\infty)\in V\cap O,\qquad
 \iota(u0^ry_*)\in V\cap\iota(X_\infty).
\]
Otherwise every $\iota(x')\in V$ has $x'=u0^\infty$. Since $V$ is
clopen and contains $\iota(x)$,
$V=\overline{V\cap\iota(X)}=\{\iota(u0^\infty)\}\subseteq O$.
Thus $O$ is dense, and every basic set disjoint from $Y$ is contained
in $O$. It follows that
\begin{equation}\label{eq:orbit-complement}
 Y=\widetilde X\setminus O .
\end{equation}

Take $x,y\in O$ and $n\in\Z$. Choose $a,b\ge0$ with $T^ax=T^by=q$.
For $m\ge\max\{b,a-n\}$ we have $T^{m+n}x=T^my=q$, so $(x,n,y)\in G|_O$.
Since $G|_O$ is \'{e}tale with discrete unit space,
\begin{equation}\label{eq:orbit-groupoid}
 G|_O\cong(O\times O)\times\Z,\qquad (x,n,y)\longmapsto((x,y),n),
\end{equation}
as discrete groupoids, with $O\times O$ the pair groupoid.
Identifying the source fibre at $z\in O$ with $O\times\Z$ via
$(y,j,z)\mapsto(y,j)$ gives
\[
 \lambda_z(1_{\{(x,n,y)\}})=E_{xy}\otimes\lambda_n ,
\]
where $E_{xy}$ is a matrix unit and $\lambda_n$ is translation on
$\ell^2(\Z)$. Taking closed linear spans gives
\begin{equation}\label{eq:orbit-ideal}
 C_r^*(G|_O)\cong\K(\ell^2(O))\otimes C_r^*(\Z)\cong C(\T)\otimes\K .
\end{equation}

The dense open invariant set $O$ and its complement $Y$ give
\eqref{eq:circle-ideal} by \eqref{eq:restriction} and \eqref{eq:orbit-ideal}.
The extension is essential by density and unital since restriction takes
$1_{\widetilde X}$ to $1_Y$. The assertions about $B_S=B(Y)$ now
follow from Proposition~\ref{prop:core}.
\end{proof}

\begin{remark}\label{rem:two-fixed-lifts}
For a Sturmian shift the discrete orbit has trivial isotropy and
gives the ideal $\K$ \cite[Section~5]{Brix},
\cite[Theorem~8.18]{CarlsenPartial}. For an infinite minimal shift
with finitely many left special elements, the corresponding ideal
is a finite direct sum of copies of $\K$ \cite[Section~5]{HW}.
In \eqref{eq:orbit-groupoid} the isotropy is $\Z$, which accounts for
the factor $C(\T)$ in \eqref{eq:orbit-ideal}.

Suppose $S$ is infinite and not thick, and $S^c$ is thick. By
\eqref{eq:past}, \eqref{eq:outside}, \eqref{eq:isolated-orbit} and
\eqref{eq:saturation}, the fixed lifts $p,q$ of $0^\infty$ satisfy
\[
 \begin{aligned}
 \widetilde P_1(q)&=\{0,1\}, & G\cdot q&=O, & \overline O&=\widetilde X,\\
 \widetilde P_1(p)&=\{0\}, & G\cdot p&=\{p\}, & \{p\}&=Y\setminus U_Y .
 \end{aligned}
\]
Thus $G\cdot q$ gives the ideal in \eqref{eq:circle-ideal}, and
$G\cdot p$ gives the quotient in \eqref{eq:inner}.
\end{remark}

\subsection{Fullness and the dimension bound}\label{subsec:full}
To prove fullness we identify the Busby image of $1_{D_Y}$.
On the circle quotient of $B_S$, the gauge action is rotation, as in \cite[Theorem~6.5]{EFS}.

\begin{proof}[Proof of Corollary~\ref{cor:uniform-bound}]
For finite or thick $S$, apply Proposition~\ref{prop:finite} or
Theorem~\ref{thm:dimension}, respectively. Suppose $S$ is infinite and
not thick. In \eqref{eq:circle-ideal} write
\[
 \rho:A_S\to B_S,\qquad I=\ker\rho=\K(\ell^2(O))\otimes C(\T),
 \qquad \beta:B_S\to Q(I),
\]
using \eqref{eq:orbit-ideal} to identify $I$. Second countability of $G$
gives separability of $I,A_S,B_S$. By Proposition~\ref{prop:core}, the Kirchberg algebra
$J=C_r^*(G|_{U_Y})$ is an essential ideal of $B_S=B(Y)$.

\smallskip\noindent\emph{Fullness.}
The projection $e=\rho(1_D)=1_{D_Y}\in J$ is nonzero since
$\iota(y_*)\in D_Y$. Let $P$ project $\ell^2(O)$ onto $\ell^2(O\cap D)$
and put $u(\zeta)=\zeta$. Under \eqref{eq:orbit-ideal}, convolution gives
\[
 \lambda(1_D)(E_{xy}\otimes u^n)=1_D(x)E_{xy}\otimes u^n
 \qquad(x,y\in O,\ n\in\Z).
\]
The $E_{xy}\otimes u^n$ span $I$ densely, so
$\lambda(1_D)=P\otimes1$.

For $s\in S$, $z_s=\iota(10^s10^\infty)$ lies in $D$ and
$T^{s+2}z_s=q$. Thus $z_s\in O\cap D$ by \eqref{eq:isolated-orbit}.
The second $1$ occurs at position $s+1$, so the points $z_s$ are
distinct. It follows that $O\cap D$ and $O$ are both countably infinite. Choose a bijection $h:O\to O\cap D$.
The isometry $V\delta_x=\delta_{h(x)}$ satisfies $VV^*=P$ and
$V\otimes1\in M(I)$, since $V$ multiplies $\K(\ell^2(O))$ into
itself on both sides. For $v=\kappa_I(V\otimes1)$, the Busby identity
in Subsection~\ref{subsec:dimension} gives
\[
 v^*v=1_{Q(I)},\qquad vv^*=\kappa_I(P\otimes1)=\beta(e).
\]

Fix $0\ne b\in(B_S)_+$ and put $L=\langle b\rangle_{B_S}$,
$M=\langle\beta(b)\rangle_{Q(I)}$. Essentiality and simplicity of $J$
give $0\ne L\cap J=J$. Since $b\in\beta^{-1}(M)$,
\[
 e\in J\subseteq L\subseteq\beta^{-1}(M),\qquad
 1_{Q(I)}=v^*\beta(e)v\in M.
\]
Thus $M=Q(I)$, proving fullness.

\smallskip\noindent\emph{Faithful nuclear dimension.}
The Kirchberg algebra $J\ne0$ absorbs $\OO_\infty$
\cite[Section~9]{BBSTWW} (see \cite[Theorem~3.15]{KP} in the unital
case). By nuclearity, \cite[Example~2.20]{EFS} gives $\fd(J)=1$.
If $S^c$ is not thick, then $B_S=J$ by Proposition~\ref{prop:core},
and hence $\fd(B_S)=1$.

Now suppose $S^c$ is thick. By \eqref{eq:inner}, $B_S/J=C(\T)$
with $J$ stable and essential. The gauge action \eqref{eq:rotation-action}
preserves $C_c(G|_{U_Y})$, hence $J$. On the quotient $(p,1,p)$ represents $u$, so
\[
 \bar\gamma_t(u)=tu,\qquad (\bar\gamma_t f)(\zeta)=f(t\zeta).
\]
If $C_0(W)$ is invariant for an open $W\subseteq\T$, then $tW=W$ for
every $t\in\T$. Transitivity gives $W=\varnothing$ or $W=\T$.

The circle is compact, metrizable and connected, and each nonempty open
subset contains a nondegenerate arc. Hence \cite[Theorem~2.22]{EFS}
gives $\fd(C(\T))=\dim\T=1$. Choose $\phi^0,\phi^1$ for $C(\T)$ as
in \eqref{eq:faithful-dim}. The only invariant ideals, $0$ and $C(\T)$,
are preserved by $\phi^0$. For the zero ideal the induced cone
homomorphism is injective by total faithfulness, and for the whole
algebra its domain is zero. Thus $(C(\T),\bar\gamma)\in\mathcal C_\T(1)$ by
Subsection~\ref{subsec:dimension}.

Let $\lambda_J$ and $\beta_J$ be the multiplier representation and the
Busby map of \eqref{eq:inner}. Essentiality gives $\ker\lambda_J=J^\perp=0$,
so for $b\in B_S$,
\[
 \beta_J(b+J)=0\iff\lambda_J(b)\in\lambda_J(J)\iff b\in J.
\]
Thus $\beta_J$ is injective. The corona of the stable Kirchberg
algebra $J$ is simple by \cite[Theorem~2.8]{Lin}, so
\eqref{eq:inner} is full. Since $J$ is stable and $\nd(J)\le\fd(J)=1$,
this extension of separable algebras is purely large by
\cite[Theorem~3.5]{EFS}, which follows from \cite{KN} and
\cite[Corollary~3.5]{Robert}.

Since $J^\perp=0$, the extension modulo $J^\perp$ in
\cite[Theorem~6.4(ii)]{EFS} is \eqref{eq:inner}. The stable Kirchberg
ideal $J$ has $\fd(J)=1$ and no nonzero proper invariant ideals.
Since $(C(\T),\bar\gamma)\in\mathcal C_\T(1)$, the theorem gives
$(B_S,\gamma)\in\mathcal C_\T(1)$. Taking the invariant ideal $0$ and
applying Theorem~\ref{thm:circle-ideal}, we obtain
\[
 1=\nd(B_S)\le\fd(B_S)\le1 .
\]

Finally, $I\cong\K\otimes C(\T)$ is stable and
$\nd(I)=\nd(C(\T))=1$ by Subsection~\ref{subsec:dimension}.
Quotient monotonicity and \eqref{eq:efs-bound} applied to the full
extension \eqref{eq:circle-ideal} give
\[
 1=\nd(B_S)\le\nd(A_S)\le\max\{\nd(I)+1,\fd(B_S)\}=2 .\qedhere
\]
\end{proof}

\begin{remark}
For $S=2\N_0$, \eqref{eq:efs-bound} still allows either value,
$1$ or $2$. In Section~\ref{sec:examples} we identify a full corner
of the even-shift algebra with the graph algebra on the right
of \cite[(1.18)]{EFS}.
\end{remark}

\section{Finite graph presentations}\label{sec:examples}

The left Krieger covers for $S=d\N_0$, $d\ge2$, contract to a common
two-vertex graph. The three-vertex cover of the even shift
($d=2$) is described in \cite[Section~2]{CarlsenSofic}. Its adjacency
matrix and the quotient by the ideal generated by the third vertex
projection appear in \cite[Section~7.1, (7.7)]{Samuel}.

\begin{cor}\label{cor:multiples}
Let $S_d=d\N_0$ for $d\ge2$, so $X_{S_2}$ is the even shift. Then
\[
 A_{S_d}\otimes\K\cong A_{S_2}\otimes\K,\qquad
 \nd(A_{S_d})=\nd(A_{S_2})\in\{1,2\}.
\]
The algebras $A_{S_d}$ are pairwise nonisomorphic. More precisely,
\[
 \bigl(K_0(A_{S_d}),[1_{A_{S_d}}]\bigr)\cong(\Z,1-d).
\]
\end{cor}

\begin{proof}
Fix $d\ge2$ and write $X=X_{S_d}$. Every ray extends to the left by
zeros. Since successive elements of $S_d$ differ by $d$, $X$ is sofic
by \cite[Section~3]{DJ}. Partition $X$ by the position of its first
$1$ modulo $d$, setting
\[
 F=\{0^\infty\},\qquad
 E_r=\{0^ky:y\in[1],\ k\equiv r\pmod d\}\quad(0\le r<d).
\]
Each $E_r$ contains $0^r1^\infty$. By \eqref{eq:past}, $P_\ell$ is
constant on $E_r$ for every $\ell$. To distinguish the classes, observe that
\[
 \{0\le j<d:10^jx\in X\}=
 \begin{cases}
  \{(-r)\bmod d\}, & x\in E_r,\\
  \{0,\ldots,d-1\}, & x\in F .
 \end{cases}
\]
Thus the past classes are $F,E_0,\ldots,E_{d-1}$.

Prefixing $0$ fixes $F$ and sends $E_r$ into $E_{r+1}$ (indices
modulo $d$). Prefixing $1$ has domain $E_0\cup F$ and image in $E_0$.
By Subsection~\ref{subsec:groupoid}, $A_{S_d}$ is the algebra of the
left Krieger cover with edges
\begin{equation}\label{eq:modular-edges}
 \begin{gathered}
 a_r:E_r\xrightarrow{0}E_{r-1}\quad(0\le r<d),\qquad
 b:E_0\xrightarrow{1}E_0,\\
 c:E_0\xrightarrow{1}F,\qquad h:F\xrightarrow{0}F .
 \end{gathered}
\end{equation}

Put $P=p_{E_0}+p_F$. The graph is finite and has no sinks, hence has
neither singular vertices nor infinite acyclic paths. Removing
$E_0$ and $F$ leaves a finite acyclic chain. By the graph contraction theorem
\cite[Theorem~3.1 and its proof]{CG}, $P$ is full and the corner
$PA_{S_d}P$ is the algebra of the contracted graph $H$.

The edges of $H$ are the positive-length paths with both endpoints in
$\{E_0,F\}$ and no intermediate visit to either vertex. Each $E_r$ with $r>0$
emits only $a_r$, so the paths are $b$, $\lambda=a_0a_{d-1}\cdots a_1$,
$c$ and $h$. With $E_0,F$ in this order and rows indexed by emitting
vertices, we have
\begin{equation}\label{eq:common-corner}
 M_H=\begin{pmatrix}2&1\\0&1\end{pmatrix},\qquad C^*(H)\cong PA_{S_d}P .
\end{equation}
The full corner and the ambient algebra are unital. Since $H$ is
independent of $d$, Brown's theorem \cite[Theorem~2.8]{Brown}
gives
\[
 A_{S_d}\otimes\K\cong C^*(H)\otimes\K\cong A_{S_2}\otimes\K .
\]
Nuclear dimension is invariant under stabilization
(Subsection~\ref{subsec:dimension}). The dimension assertion now follows
from Corollary~\ref{cor:uniform-bound}.

For related cokernel computations using minimal right-resolving
presentations, see \cite{DJcomp}. To compute $[1_{A_{S_d}}]$ from the
left Krieger cover, put $x=[p_{E_0}]$ and $f=[p_F]$.
The graph in \eqref{eq:modular-edges} has no sinks, so the vertex
relations for $K_0$
\cite[Theorem~7.16]{Raeburn} are
\[
 [p_{E_r}]=[p_{E_{r-1}}]\ (1\le r<d),\qquad
 x=x+[p_{E_{d-1}}]+f,\qquad f=f .
\]
In particular $[p_{E_r}]=x$ for all $r$, and
\begin{equation}\label{eq:scaled-k}
 K_0(A_{S_d})=(\Z x\oplus\Z f)/\langle x+f\rangle=\Z f,\qquad
 [1_{A_{S_d}}]=dx+f=(1-d)f .
\end{equation}
An isomorphism $A_{S_d}\cong A_{S_e}$ preserves the unit class.
Since $\operatorname{Aut}(\Z)=\{-\mathrm{id},\mathrm{id}\}$, we
obtain $|1-d|=|1-e|$ and hence $d=e$ for $d,e\ge2$.
\end{proof}

Let $G_H$ be the groupoid of the edge shift on $H^\infty$, and let
$O=G_H\cdot h^\infty$. Since $F$ emits only $h$, we have
\[
 \begin{aligned}
 {[F]}&=\{h^\infty\},\qquad H^\infty\setminus O=\{b,\lambda\}^{\N_0},\\
 O&=\{h^\infty\}\sqcup
 \{\eta c h^\infty:\eta\text{ is a finite word in }b,\lambda\}.
 \end{aligned}
\]
Here $\eta$ may be empty. The cylinder $[\eta c]$ consists of the
single path $\eta c h^\infty$. Thus $O$ is open, discrete and
countably infinite. Every path in $O$ eventually reaches the fixed
point $h^\infty$, so \eqref{eq:orbit-groupoid}--\eqref{eq:orbit-ideal} give
\[
 G_H|_O\cong (O\times O)\times\Z,\qquad
 C_r^*(G_H|_O)\cong\K(\ell^2(O))\otimes C(\T).
\]
Under the latter isomorphism, $p_F$ corresponds to the full projection
$E_{h^\infty,h^\infty}\otimes 1$. Hence
$\langle p_F\rangle_{C^*(H)}=C_r^*(G_H|_O)$.

On $H^\infty\setminus O$ the only edges are the two loops at $E_0$.
The Cuntz--Krieger relations \eqref{eq:graph-relations} and the
universal property of the graph algebra identify the algebra of this
reduction with $\OO_2$. Applying \eqref{eq:restriction} to the edge shift on the compact
zero-dimensional space $H^\infty$ gives
\begin{equation}\label{eq:corner-extension}
 0\longrightarrow C(\T)\otimes\K\longrightarrow C^*(H)
   \longrightarrow\OO_2\longrightarrow0.
\end{equation}
The graph $H$ appears in \cite[Remark~5.3]{ENSW} and, with the opposite
arrow convention, on the right of \cite[(1.18)]{EFS}. By
\eqref{eq:common-corner}, $\nd(C^*(H))=\nd(A_{S_d})$ for all $d\ge2$.

For finite $S$, the distance to the next $1$ gives a graph presentation
of $X_S$.

\begin{prop}\label{prop:finite}
Let $\varnothing\ne S\subseteq\N_0$ be finite. If $S=\{s\}$, then
$A_S\cong M_{s+1}(C(\T))$. If $|S|\ge2$, then $A_S$ is a Kirchberg
algebra. In both cases $\nd(A_S)=1$.
\end{prop}

\begin{proof}
Fix a nonempty finite $S$ and put $M=\max S$. Let $E$ have vertices
$0,\ldots,M$ and labelled edges
\[
 j\xrightarrow{0}j-1\quad(1\le j\le M),\qquad
 0\xrightarrow{1}s\quad(s\in S).
\]
An infinite path starting at $j$ begins with the labels $0^j1$.
After each $1$ the path is at some $s\in S$, so the next labels are
$0^s1$. Hence the label sequence lies in $X_S$.

Conversely, let $x\in X_S$ and set $v_k=\min\{j\ge0:x_{k+j}=1\}$.
The word $0^{M+1}$ is forbidden, so $0\le v_k\le M$ and
\[
 x_k=0\ \Longrightarrow\ v_k>0,\ v_{k+1}=v_k-1,\qquad
 x_k=1\ \Longrightarrow\ v_k=0,\ v_{k+1}\in S .
\]
Thus $v_k\xrightarrow{x_k}v_{k+1}$ is the unique possible $k$th
edge. It is determined by $x_{[k,k+M+2)}$, so the labelling map
$E^\infty\to X_S$ is a conjugacy. Since $X_S$ is of finite type by
Subsection~\ref{subsec:cover}, its canonical cover map
$\widetilde X_S\to X_S$ is a conjugacy
\cite[Section~2.1]{BC}. Hence $A_S\cong C^*(E)$ by
Subsection~\ref{subsec:groupoid}.

If $|S|\ge2$, each vertex reaches $0$, and $0$ reaches every vertex
via $M$. Thus $E$ is cofinal and each vertex reaches a cycle. Every
cycle passes through $0$ and has an exit there since $0$ emits at
least two edges. By \cite[Propositions~5.1 and~5.3]{BPRS}, $C^*(E)$
is simple and purely infinite. Its groupoid is second countable
and amenable by Subsection~\ref{subsec:groupoid}, so $C^*(E)$ is
separable and nuclear. It follows that $A_S$ is a Kirchberg algebra and
$\nd(A_S)=1$ \cite[Theorem~G]{BBSTWW}.

If $S=\{s\}$, then $E$ is a cycle of length $s+1$ (a loop when $s=0$).
By \cite[Example~2.14]{Raeburn} and Subsection~\ref{subsec:dimension},
\[
 A_S\cong M_{s+1}(C(\T)),\qquad \nd(A_S)=\dim\T=1 .\qedhere
\]
\end{proof}

\section*{Declaration of AI use}
The author used OpenAI's ChatGPT to assist in checking the
proofs and in editing and organizing the manuscript. The author takes full
responsibility for its mathematical content.


\begin{thebibliography}{99}

\bibitem{DJ}
D.~Ahmadi Dastjerdi and S.~Jangjoo, Dynamics and topology of $S$-gap shifts,
\textit{Topology Appl.} \textbf{159} (2012), 2654--2661.

\bibitem{DJcomp}
D.~Ahmadi Dastjerdi and S.~Jangjoo, Computations on sofic $S$-gap shifts,
\textit{Qual. Theory Dyn. Syst.} \textbf{12} (2013), 393--406.

\bibitem{AD}
C.~Anantharaman-Delaroche, Purely infinite $C^*$-algebras arising from
dynamical systems, \textit{Bull. Soc. Math. France} \textbf{125} (1997), 199--225.

\bibitem{BPRS}
T.~Bates, D.~Pask, I.~Raeburn and W.~Szyma\'nski,
The $C^*$-algebras of row-finite graphs,
\textit{New York J. Math.} \textbf{6} (2000), 307--324.

\bibitem{BBSTWW}
J.~Bosa, N.~P. Brown, Y.~Sato, A.~Tikuisis, S.~White and W.~Winter,
Covering dimension of $C^*$-algebras and 2-coloured classification,
\textit{Mem. Amer. Math. Soc.} \textbf{257} (2019), no.~1233.

\bibitem{Brix}
K.~A. Brix, Sturmian subshifts and their $C^*$-algebras,
\textit{J. Operator Theory} \textbf{90} (2023), 523--544.

\bibitem{BC}
K.~A. Brix and T.~M. Carlsen,
$C^*$-algebras, groupoids and covers of shift spaces,
\textit{Trans. Amer. Math. Soc. Ser.~B} \textbf{7} (2020), 134--185.

\bibitem{Brown}
L.~G. Brown, Stable isomorphism of hereditary subalgebras of
$C^*$-algebras, \textit{Pacific J. Math.} \textbf{71} (1977), 335--348.

\bibitem{BCFS}
J.~Brown, L.~O. Clark, C.~Farthing and A.~Sims,
Simplicity of algebras associated to \'{e}tale groupoids,
\textit{Semigroup Forum} \textbf{88} (2014), 433--452.

\bibitem{BCS}
J.~Brown, L.~O. Clark and A.~Sierakowski,
Purely infinite $C^*$-algebras associated to \'{e}tale groupoids,
\textit{Ergodic Theory Dynam. Systems} \textbf{35} (2015), 2397--2411.

\bibitem{CarlsenSofic}
T.~M. Carlsen, On $C^*$-algebras associated with sofic shifts,
\textit{J. Operator Theory} \textbf{49} (2003), 203--212.

\bibitem{CarlsenThesis}
T.~M. Carlsen, \textit{Operator Algebraic Applications in Symbolic Dynamics},
Ph.D. thesis, University of Copenhagen, 2004.

\bibitem{CarlsenPartial}
T.~M. Carlsen, Symbolic dynamics, partial dynamical systems, Boolean
algebras and $C^*$-algebras generated by partial isometries,
\href{https://arxiv.org/abs/math/0604165}{arXiv:math/0604165} (2006).

\bibitem{Carlsen}
T.~M. Carlsen, Cuntz--Pimsner $C^*$-algebras associated with subshifts,
\textit{Internat. J. Math.} \textbf{19} (2008), 47--70.

\bibitem{CG}
T.~Crisp and D.~Gow, Contractible subgraphs and Morita equivalence of
graph $C^*$-algebras, \textit{Proc. Amer. Math. Soc.} \textbf{134} (2006), 2003--2013.

\bibitem{Cuntz}
J.~Cuntz, Simple $C^*$-algebras generated by isometries,
\textit{Comm. Math. Phys.} \textbf{57} (1977), 173--185.

\bibitem{Deaconu}
V.~Deaconu, Groupoids associated with endomorphisms,
\textit{Trans. Amer. Math. Soc.} \textbf{347} (1995), 1779--1786.

\bibitem{EK}
G.~A. Elliott and D.~Kucerovsky, An abstract Voiculescu--Brown--Douglas--Fillmore
absorption theorem, \textit{Pacific J. Math.} \textbf{198} (2001), 385--409.

\bibitem{EFS}
S.~Evington, G.~Faurot and C.~Schafhauser, The nuclear dimension of
extensions and graph $C^*$-algebras,
\href{https://arxiv.org/abs/2611.03082}{arXiv:2611.03082} (2026).

\bibitem{ENSW}
S.~Evington, A.~C.~S. Ng, A.~Sims and S.~White,
Nuclear dimension of extensions of commutative $C^*$-algebras by
Kirchberg algebras, \textit{Math. Z.} \textbf{310} (2025), Paper No.~89.
\href{https://doi.org/10.1007/s00209-025-03787-7}{doi:10.1007/s00209-025-03787-7}.

\bibitem{HW}
Z.~He and S.~Wei, A note on the nuclear dimension of Cuntz--Pimsner
$C^*$-algebras associated with minimal shift spaces,
\textit{Canad. J. Math.} \textbf{76} (2024), 104--125.

\bibitem{KP}
E.~Kirchberg and N.~C. Phillips, Embedding of exact $C^*$-algebras and continuous
fields in the Cuntz algebra $\mathcal O_2$,
\textit{J. Reine Angew. Math.} \textbf{525} (2000), 17--53.

\bibitem{Krieger}
W.~Krieger, On sofic systems. I,
\textit{Israel J. Math.} \textbf{48} (1984), 305--330.

\bibitem{KN}
D.~Kucerovsky and P.~W. Ng, The corona factorization property and approximate
unitary equivalence, \textit{Houston J. Math.} \textbf{32} (2006), 531--550.

\bibitem{KPRR}
A.~Kumjian, D.~Pask, I.~Raeburn and J.~Renault,
Graphs, groupoids, and Cuntz--Krieger algebras,
\textit{J. Funct. Anal.} \textbf{144} (1997), 505--541.

\bibitem{Lin}
H.~X. Lin, Simple $C^*$-algebras with continuous scales and simple
corona algebras, \textit{Proc. Amer. Math. Soc.} \textbf{112} (1991), 871--880.

\bibitem{LM}
D.~Lind and B.~Marcus, \textit{An Introduction to Symbolic Dynamics and Coding},
second edition, Cambridge University Press, Cambridge, 2021.

\bibitem{Raeburn}
I. Raeburn, \textit{Graph Algebras}, CBMS Regional Conference Series
in Mathematics, vol.~103, American Mathematical Society, Providence, RI, 2005.

\bibitem{RW}
J.~Renault and D.~P. Williams, Amenability of groupoids arising from partial
semigroup actions and topological higher rank graphs,
\textit{Trans. Amer. Math. Soc.} \textbf{369} (2017), 2255--2283.

\bibitem{Robert}
L.~Robert, Nuclear dimension and $n$-comparison,
\textit{M\"unster J. Math.} \textbf{4} (2011), 65--71.

\bibitem{RS}
J.~Rosenberg and C.~Schochet, The K\"unneth theorem and the universal
coefficient theorem for Kasparov's generalized $K$-functor,
\textit{Duke Math. J.} \textbf{55} (1987), 431--474.

\bibitem{RSS}
E.~Ruiz, A.~Sims and A.~P.~W. S{\o}rensen,
UCT-Kirchberg algebras have nuclear dimension one,
\textit{Adv. Math.} \textbf{279} (2015), 1--28.

\bibitem{Samuel}
J.~N. Samuel, \textit{$C^*$-algebras of sofic shifts},
Ph.D. thesis, University of Victoria, 1998.

\bibitem{Sims}
A.~Sims, \'{E}tale groupoids and their $C^*$-algebras,
\href{https://arxiv.org/abs/1710.10897}{arXiv:1710.10897}.

\bibitem{Tu}
J.-L. Tu, La conjecture de Baum--Connes pour les feuilletages moyennables,
\textit{$K$-Theory} \textbf{17} (1999), 215--264.

\bibitem{Wei}
S.~Wei, Nuclear dimension of Cuntz--Pimsner $C^*$-algebras of
one-sided subshifts, \href{https://arxiv.org/abs/2612.05346}{arXiv:2612.05346}
(2026).

\bibitem{WZorder}
W.~Winter and J.~Zacharias, Completely positive maps of order zero,
\textit{M\"unster J. Math.} \textbf{2} (2009), 311--324.

\bibitem{WZ}
W.~Winter and J.~Zacharias, The nuclear dimension of $C^*$-algebras,
\textit{Adv. Math.} \textbf{224} (2010), 461--498.

\bibitem{Zhang}
S.~Zhang, Certain $C^*$-algebras with real rank zero and their corona
and multiplier algebras. Part~I,
\textit{Pacific J. Math.} \textbf{155} (1992), 169--197.

\end{thebibliography}
\end{document}